\documentclass[11pt]{amsart}

\usepackage{amsmath,amssymb}
\usepackage[hidelinks]{hyperref}

\numberwithin{equation}{section}

\theoremstyle{plain}
\newtheorem{thm}{Theorem}[section]
\newtheorem{lem}[thm]{Lemma}
\newtheorem{proposition}[thm]{Proposition}
\newtheorem{cor}[thm]{Corollary}
\theoremstyle{definition}
\newtheorem{defn}[thm]{Definition}
\newtheorem{rem}[thm]{Remark}

\DeclareMathOperator{\Prop}{prop}
\DeclareMathOperator{\Range}{Range}
\DeclareMathOperator{\Rep}{Rep}
\DeclareMathOperator{\Image}{Im}
\newcommand{\red}{\mathrm{red}}

\newcommand{\cLp}{\mathcal{L}^p}
\newcommand{\Cu}{C_u[Z]}
\newcommand{\Cp}{\mathbb{C}^p[Z]}
\newcommand{\Cpm}{C^p_{\max}(Z)}
\newcommand{\Bp}{B^p(Z)}
\newcommand{\PN}{P_N}
\newcommand{\lpN}{\ell^p(\mathbb{N})}
\newcommand{\lpZ}{\ell^p(Z)}

\title[Maximal $L^p$ coarse Baum--Connes]{Geometric Banach property (T) and the maximal $L^p$ coarse
Baum--Connes conjecture}

\author[G. Li and S. Yu]{Guoqiang Li\textsuperscript{1,2,*} and Shuhui Yu\textsuperscript{3}}
\address{\textsuperscript{1}School of Mathematics and Statistics, Guizhou University of Finance and Economics, Guiyang 550025, China}
\address{\textsuperscript{2}School of Big Data Statistics, Guizhou University of Finance and Economics, Guiyang 550025, China}
\email{guoqiangli@mail.gufe.edu.cn}
\address{\textsuperscript{3}School of Economics, Guizhou University of Finance and Economics, Guiyang 550025, China}
\email{ysh503023@163.com}
\address{\textsuperscript{*}Corresponding author: Guoqiang Li}
\date{}


\begin{document}

\maketitle

\begin{abstract}
We prove that, for $1<p<\infty$, neither of the two maximal $L^p$
coarse Baum--Connes assembly maps is surjective for the box space
$X=\square G$ of a finitely generated, residually finite, hyperbolic
group, provided $X$ has geometric property $(T_{\cLp})$. 
\end{abstract}

\section{Introduction}

Geometric property (T) was introduced by Willett and Yu as a strong form of
expansion for bounded geometry metric spaces, with applications to the
failure of surjectivity of the maximal coarse Baum--Connes assembly map for
expanders \cite{WY12,WY14}. Its characterization by a Kazhdan projection in
the maximal uniform Roe algebra is due to Vergara \cite{Ver}. Guo and Wang \cite{GW} introduce geometric property $(T_{\cLp})$ for the
family $\cLp$ of all $L^p$-spaces and prove that it is equivalent to the
existence of a Kazhdan projection $p_u$ in $C^p_{\max}(X)=C_{\cLp,\max}(X)$.
A finitely generated residually finite group with property $(T_{\cLp})$
gives box spaces with geometric property $(T_{\cLp})$ by
\cite{GW}. Groups with Kazhdan's property (T) supply such
examples by \cite{WY12} and \cite{GW}.

Section~8 of \cite{GW} passes to the algebraic $L^p$-Roe algebra $\Cp$ of
locally compact, finite propagation operators on $\lpZ\otimes_p\lpN$, with
$Z$ a countable dense subset of $X$, and defines two maximal norms
\begin{equation}\label{maxnorm}
\|T\|_{\max,*}=\sup_\pi\|\pi(T)\|,\qquad *=\cLp,\ \ell^p.
\end{equation}
Here $\pi$ runs over representations on spaces of $\cLp$ and on $\ell^p$ respectively.
Their completions are denoted $C^p_{\max,*}(Z)$. The authors state that both
completions contain Kazhdan projections for spaces with geometric property
$(T_{\cLp})$ and ask whether these give counterexamples to the maximal
$L^p$ coarse
Baum--Connes conjecture. Section~4 of \cite{GW} treats the scalar uniform
algebra $C_u[X]$. The construction for $\Cp$ is supplied in
Section~\ref{stab} by the homomorphism $J(T)=T\otimes\PN$, which is
non-unital as $\Cp$ has no unit.

We answer this question for $X=\square G$. By the classification of ranges
of contractive projections on $L^p$-spaces \cite{And,BL,Dou}, $J$ extends
with constant one to both maximal completions, so $p_X=\bar J_*(p_u)$ is a
Kazhdan projection in each. The same bound applies for $*=\cLp$ and
$*=\ell^p$. The canonical quotient to the reduced Roe algebra sends $p_X$
to the non-compact ghost idempotent $Q$ of \cite{CN}, and a commuting
square carries the reduced obstruction of \cite[Theorem 5.2]{CN} back to
the maximal assembly maps.

\begin{thm}\label{main}
Assume that $1<p<\infty$, $G$ is a finitely generated, residually finite,
hyperbolic group, and its box space $X=\square G$ has geometric property
$(T_{\cLp})$. Then the two assembly maps
\[
\mu_{\max,*}:\ \lim_{R\to\infty}K_0\big(C^p_{L,\max,*}(P_RZ)\big)
\longrightarrow K_0\big(C^p_{\max,*}(Z)\big),\qquad *=\cLp,\ \ell^p,
\]
are not surjective.
\end{thm}

\section{The stabilization map}\label{stab}

First, we recall the definitions and results of \cite{GW} used below.

Let $\cLp$ denote the family of all $L^p$-spaces. Fix a countable discrete
set $Z$: for discrete $X$ of bounded geometry take $Z=X$, and otherwise
take a net in $X$.
All partial translations, coefficients and suprema below are taken over
$Z$. Write $\Cu$ for the scalar uniform algebra with its $\ell^1$-norm,
$\Cpm:=C_{\cLp,\max}(Z)$ for the maximal uniform $L^p$-Roe algebra of
\cite[Definition 4.1]{GW}, $\Cp$ for the algebraic $L^p$-Roe algebra on
$\lpZ\otimes_p\lpN$, and $\Bp$ for its closure in $B(\lpZ\otimes_p\lpN)$.

For a representation $\pi:\Cu\to L(B)$, write $B^\pi$ for the invariant
vectors and $\widetilde{\pi}$ for the induced representation on
$B/B^\pi$. Fix a generating entourage $E_0$ of $Z$ and let $\Phi$ denote
the corresponding map on partial translations.

\begin{defn}[{see \cite{GW}}]\label{gbpt}
Let $\mathcal{B}$ be a family of Banach spaces and let $\pi:\Cu\to L(B)$ be
a representation on some $B\in\mathcal{B}$. The representation $\pi$ is
said to have a \emph{spectral gap} if there is $c>0$ such that for every
unit vector $[\xi]\in B/B^\pi$ there exists a partial translation $V$ with
$\operatorname{supp}(V)\subseteq E_0$ satisfying
\[
\|\widetilde{\pi}(V)[\xi]-\widetilde{\pi}(\Phi(V))[\xi]\|\ge c .
\]
A space $X$ is said to have \emph{geometric Banach property}
$(T_{\mathcal{B}})$ if every such representation has a spectral gap. $X$
has \emph{uniform} $(T_{\mathcal{B}})$ if one constant $c>0$ serves all
these representations.
\end{defn}

When $\mathcal{B}=\cLp$ we write geometric property $(T_{\cLp})$ for the
uniform form.

\begin{proposition}[{see \cite{GW}}]\label{uniformgap}
A space $X$ has geometric property $(T_{\cLp})$ if and only if $X$ has
geometric property $(T_{L^p(\mu)})$ for every $L^p$-space $L^p(\mu)$.
\end{proposition}

By \cite[Theorem 7.1]{GW}, geometric property $(T_{\cLp})$ is invariant
under coarse equivalence.

\begin{lem}[{see \cite{GW}}]\label{gen}
The generating entourage $E_0$ is covered by full partial translations
$A_1,\dots,A_n$. Set
\[
\Delta=1-\frac1n\sum_{i=1}^n A_i,\qquad
A=1-\frac{\Delta}{2}=\frac1n\sum_{i=1}^n\frac{1+A_i}{2}.
\]
\end{lem}

\begin{thm}[{see \cite{GW}}]\label{GWkaz}
Let $X$ have geometric property $(T_{\cLp})$. Then there is a Kazhdan
projection, an idempotent $p_u\in\Cpm$ with
\[\sum_{k\ge0}\|A^k-p_u\|_{\Cpm}<\infty,\] such that for every
representation $\pi$ of $\Cu$ on a space of $\cLp$ the image
$\pi(p_u)=p_\pi$ is the projection onto the invariant vectors.
\end{thm}

\begin{lem}[{see \cite{GW}}]\label{GWrate}
Let $B$ be a uniformly convex Banach space and $\pi:\Cu\to L(B)$ a
representation with a spectral gap. Then
$\|\pi(A)^k-p_\pi\|\le\lambda^k$ with $\lambda<1$ determined by the gap.
\end{lem}

\begin{lem}[{see \cite{GW}}]\label{GWdecomp}
For a representation of $\Cu$ on a uniformly convex Banach space $B$, the
invariant vectors $B^\pi$ and the annihilator $B_\pi$ of the dual invariant
functionals give a complemented decomposition $B=B^\pi\oplus B_\pi$, and
$p_\pi$ is the projection onto $B^\pi$ along $B_\pi$.
\end{lem}

The stabilized algebra carries the operator-valued form of the $\ell^1$-norm of \cite{GW}, with scalar coefficients replaced by $\mathcal{K}(\lpN)$-valued ones.

\begin{defn}\label{stabnorm}
For $T\in\Cp$ define
\[
\|T\|_{\ell^1,\mathrm{op}}=\inf\Big\{\sum_i\sup_{z\in Z}\|F_i(z)\|:\
T=\sum_i F_i(V_i\otimes I)\Big\},
\]
where each $V_i$ is a partial translation of $Z$ and
$F_i\in\ell^\infty(Z,\mathcal{K}(\lpN))$.
\end{defn}

A representation of the non-unital algebra $\Cp$ on an $L^p$-space or
$\ell^p$ is a homomorphism \[\pi:\Cp\to L(E)\] contractive relative to
$\|\cdot\|_{\ell^1,\mathrm{op}}$. Equivalently, one works on the unitization
$\Cp^+=\Cp\oplus\mathbb C1$ with
\[\|a+\lambda1\|=\|a\|_{\ell^1,\mathrm{op}}+|\lambda|\] and
\[\tilde\pi(a+\lambda1)=\pi(a)+\lambda I_E ,\] both readings giving
\eqref{maxnorm}. Here $J(1)=1\otimes\PN$ is an idempotent of $\Cp$.

\begin{defn}\label{locmax}
For $R>0$ the maximal $L^p$ localization algebra $C^p_{L,\max,*}(P_RZ)$ is
defined to be the completion, in the norm
$\|f\|=\sup_t\|f(t)\|_{\max,*}$, of the algebra of bounded functions
$f:[0,\infty)\to\mathbb{C}^p[P_RZ]$ which are uniformly continuous in
$\|\cdot\|_{\max,*}$ and satisfy $\Prop(f(t))\to0$ as $t\to\infty$.
\end{defn}

This is \cite[Definition 2.4]{CN} with the reduced norm replaced by
$\|\cdot\|_{\max,*}$. The definition in \cite[Definition 2.10]{ZZ} uses uniformly bounded
propagation. Write $e_{\max},e$ for evaluation at zero and
$i_R^{\max},i_R^{\red}$ for the Rips inclusions.

\begin{lem}\label{decomp}
Every $T\in\Cp$ is a finite sum $\sum_iF_i(V_i\otimes I)$. The norm
$\|\cdot\|_{\ell^1,\mathrm{op}}$ is submultiplicative. The three norms
satisfy
\begin{equation}\label{chain}
\|T\|_{\mathrm{red}}\le\|T\|_{\max,*}\le\|T\|_{\ell^1,\mathrm{op}},
\qquad T\in\Cp .
\end{equation}
\end{lem}

\begin{proof}
For $T$ of propagation $R$, bounded geometry gives
\[N_R=\sup_z|B(z,R)|<\infty,\]
and Lemma~\ref{gen} covers the relations of propagation at most $R$ by
finitely many disjoint graphs. Cutting into
disjoint pieces with \[F_i(z)=T_{z,t_i^{-1}(z)}\] gives the finite sum,
local compactness making each entry compact and
\[\sup_z\|F_i(z)\|\le\|T\|_{\mathrm{red}}.\]
For a partial bijection $t$,
\[(V\otimes I)F=(t^*F)(V\otimes I)\] with
\[\sup_z\|(t^*F)(z)\|\le\sup_z\|F(z)\|,\]
so the norm is submultiplicative: $(V\otimes I)(V'\otimes I)$ is again
a partial translation times a coefficient, and
$\sup_z\|F(z)G(z)\|\le\sup_z\|F(z)\|\sup_z\|G(z)\|$.
As $\iota$ is among the representations in \eqref{maxnorm} and
contractivity bounds the others, \eqref{chain} follows.
\end{proof}

\begin{lem}\label{proj}
For $1<p<\infty$, let $Q$ be a nonzero contractive projection on an
$L^p$-space $E$. Then $\|Q\|=1$ and $QE$ is isometric to some
$L^p(\nu)$.
\end{lem}

\begin{proof}
A nonzero idempotent has norm at least $1$, so $\|Q\|=1$. For $p\neq2$,
\cite{BL} proves that $QE$ is isometric to some $L^p(\nu)$, extending
\cite{Dou,And} to arbitrary measure spaces. For $p=2$, $Q$ is an
orthogonal projection and $QE$ is a Hilbert space, hence isometric to
$\ell^2(\kappa)$.
\end{proof}

\begin{rem}\label{escape}
For $E=\ell^p$ the range $Q_\pi E\cong L^p(\nu)$ lies in the
$\cLp$-class of \cite{GW}, which is the class controlling the
compressed representations below. Separable and arbitrary $L^p$-spaces
are both covered by Lemma~\ref{proj} and Proposition~\ref{uniformgap}.
\end{rem}

Define $J:\Cu\to\Cp$ by \[J(T)=T\otimes\PN,\]
so that
\[J(T)_{(z,m),(w,n)}=T_{zw}\delta_{m1}\delta_{n1}.\]

\begin{lem}\label{basic}
$J$ is a Banach algebra homomorphism preserving finite propagation and
local compactness, with $\|J(T)\|_{\ell^1,\mathrm{op}}\le\|T\|_{\ell^1}$ for
$T\in\Cu$ and $J(1)=1\otimes\PN$ an idempotent of the non-unital algebra
$\Cp$.
\end{lem}

\begin{proof}
For $w=\sum_n u_n\otimes e_n$ one has \[J(T)w=Tu_1\otimes e_1,\]
so
\[\|J(T)\|\le\|T\|_{B(\lpZ)}\le\|T\|_{\ell^1},\]
and $\PN^2=\PN$ gives
multiplicativity. Finite propagation is preserved since
\[(\chi_V\otimes I)J(T)(\chi_U\otimes I)=(\chi_VT\chi_U)\otimes\PN,\]
and local compactness since \[(\chi_K\otimes I)J(T)=(\chi_KT)\otimes\PN\]
is of finite rank for bounded $K$. Writing $T=\sum_i f_iV_i$ gives
\[J(T)=\sum_i(f_i\PN)(V_i\otimes I)\] and the norm inequality.
\end{proof}

Let $\pi$ be a representation of $\Cp$ on $E$ and put $Q_\pi=\pi(J(1))$.
Then \[Q_\pi^2=Q_\pi,\quad\|Q_\pi\|\le1,\] and $J(T)=J(1)J(T)J(1)$ gives
\begin{equation}\label{corner}
\pi(J(T))=Q_\pi\,\pi(J(T))\,Q_\pi .
\end{equation}
If $Q_\pi=0$ then $\pi(J(T))=0$. Otherwise Lemma~\ref{proj} gives
$\|Q_\pi\|=1$, and \[\rho_{Q_\pi}(T):=\pi(J(T))|_{Q_\pi E}\] is a unital
representation of $\Cu$ with
\[\|\rho_{Q_\pi}(T)\|\le\|J(T)\|_{\ell^1,\mathrm{op}}\le\|T\|_{\ell^1}\] by
Lemma~\ref{basic}. Restriction gives
\[\|\pi(J(T))\|=\|\rho_{Q_\pi}(T)\|.\] Conjugating by an isometry
$U:Q_\pi E\to L^p(\nu)$ yields
\[\tilde\rho_{Q_\pi}=U\rho_{Q_\pi}U^{-1}\in\Rep_{\cLp}(\Cu)\] by
Remark~\ref{escape}.

\begin{thm}\label{constone}
For every $T\in\Cu$ and $*=\cLp,\ \ell^p$,
\[
\|J(T)\|_{\max,*}\le\|T\|_{\Cpm}.
\]
The constant is $1$ and the right-hand side is the same for both values
of $*$.
\end{thm}

\begin{proof}
For an allowed $\pi$,
\[
\|\pi(J(T))\|=\|\tilde\rho_{Q_\pi}(T)\|
\le\sup_{\sigma\in\Rep_{\cLp}(\Cu)}\|\sigma(T)\|=\|T\|_{\Cpm}.
\]
By Remark~\ref{escape} this bound is the same number for $*=\cLp$ and
$*=\ell^p$. Taking the supremum over $\pi$ in either class of
\eqref{maxnorm} gives the assertion.
\end{proof}

Since $\Cu$ is dense in $\Cpm$, $J$ extends to a contractive homomorphism
\[
\bar J_*:\Cpm\longrightarrow C^p_{\max,*}(Z),\qquad *=\cLp,\ \ell^p.
\]
Put $p_X^{(*)}=\bar J_*(p_u)$.

\begin{cor}\label{kazhdan}
The elements $p_X^{(*)}$ are idempotents with
\[\sum_{k\ge0}\|J(A^k)-p_X^{(*)}\|_{\max,*}<\infty.\]
\end{cor}

\begin{proof}
By Theorem~\ref{GWkaz}, $p_u^2=p_u$ and
\[\sum_{k\ge0}\|A^k-p_u\|_{\Cpm}<\infty.\] Since $\bar J_*$ extends $J$
contractively, \[\big(p_X^{(*)}\big)^2=p_X^{(*)}\] and
\[
\sum_{k\ge0}\|J(A^k)-p_X^{(*)}\|_{\max,*}
\le\sum_{k\ge0}\|A^k-p_u\|_{\Cpm}<\infty .
\]
\end{proof}

The same bound holds for any such norm $N$.

\begin{proposition}\label{defindep}
Let $N$ be a submultiplicative algebra norm on $\Cp$ satisfying
\[\|\cdot\|_{\mathrm{red}}\le N\le\|\cdot\|_{\ell^1,\mathrm{op}}\] and
\[N(F(V\otimes I))\le\sup_{z\in Z}\|F(z)\|\] for all
$F\in\ell^\infty(Z,\mathcal{K}(\lpN))$ and all partial translations $V$.
Taking the supremum in \eqref{maxnorm} over representations contractive
relative to $N$ gives norms $\|\cdot\|_{\max,*}^N$ with
\[
\|\cdot\|_{\mathrm{red}}\le\|\cdot\|_{\max,*}^N\le N,\qquad
\|J(T)\|_{\max,*}^N\le\|T\|_{\Cpm},
\]
where $T\in\Cu,\ *=\cLp,\ \ell^p$.
\end{proposition}

\begin{proof}
The generating estimate is the operator-valued form of
$\|fV\|\le\|f\|_\infty$ in \cite[Section 2]{GW}.

Let $\pi$ be $N$-contractive. The unitization above with $N(a)+|\lambda|$
gives $Q_\pi=\pi(J(1))$ idempotent with $\|Q_\pi\|\le1$. By
Lemma~\ref{basic} and $N\le\|\cdot\|_{\ell^1,\mathrm{op}}$,
$N(J(T))\le\|J(T)\|_{\ell^1,\mathrm{op}}\le\|T\|_{\ell^1}$, so
$\rho_{Q_\pi}$ is contractive relative to the scalar $\ell^1$-norm and
the proof of Theorem~\ref{constone} applies verbatim, with constant one
and uniformly in $*$.

The remaining constructions depend only on
$\|\cdot\|_{\mathrm{red}}\le\|\cdot\|_{\max,*}^N$, the evaluation identity
and $K_0$-functoriality. Replacing $\|\cdot\|_{\max,*}$ by
$\|\cdot\|_{\max,*}^N$ throughout gives the same contradiction.
\end{proof}

\section{The reduced image and the ghost idempotent}\label{reduced}

From now on $p\in(1,\infty)$, $G$ is finitely generated, residually
finite, hyperbolic, and $X=\square G$ has geometric property
$(T_{\cLp})$ as in Theorem~\ref{main}. Write
\[
X=\bigsqcup_i F_i,\qquad F_i=G/N_i,\qquad
\bigcap_i N_i=\{e\},\qquad |F_i|\to\infty .
\]
Let $M_i$ be the all-ones matrix on $F_i$ and put
\[q_i=M_i/|F_i|,\quad q=\bigoplus_i q_i.\]

In this section we identify the reduced image of the Kazhdan projection
of Section~\ref{stab}. We prove that \[\lambda_{*,X}(p_X^{(*)})=Q\] for
$Q=q\otimes\PN$, that $Q$ is a non-compact ghost idempotent, and that
$d_*[Q]=(1,1,1,\dots)\neq0$ in
$\prod_i\mathbb{Z}/\bigoplus_i\mathbb{Z}$. The argument of
\cite[Theorem 5.2]{CN}, recalled below, then gives
$[Q]\notin\Image\mu_{\red}$.

By \eqref{chain} the reduced representation $\iota$ extends to a continuous
homomorphism
\[
\lambda_{*,X}:C^p_{\max,*}(Z)\longrightarrow\Bp
\]
whose image contains $\Cp$ and is therefore dense. For each $R$ there is an analogous map
\[\lambda_{*,P_R}:C^p_{\max,*}(P_RZ)\to B^p(P_RZ).\] On
$\mathbb{C}^p[P_RZ]$ the maps $\lambda_{*,P_R}$, $\lambda_{*,X}$ and
$\iota$ coincide, and the Rips inclusions are induced by coarse equivalence,
so
\begin{equation}\label{rips}
\lambda_{*,X}\circ i_R^{\max}=i_R^{\red}\circ\lambda_{*,P_R}.
\end{equation}

\begin{proposition}\label{image}
With $\PN$ as above and $Q(x,y)=q(x,y)\PN$,
\[
\lambda_{*,X}\big(p_X^{(*)}\big)=Q,\qquad *=\cLp,\ \ell^p.
\]
\end{proposition}

\begin{proof}
Put $E=\lpZ\otimes_p\lpN$. Then \[Q_\iota=\iota(J(1))=1\otimes\PN\] and
\[Q_\iota E\cong\lpZ .\] 
Let \[\rho=(\iota\circ J)|_{Q_\iota E},\] so that
$\rho(T)=T$ is the uniform reduced representation of $\Cu$ on $\lpZ$.

On the block $F_i$, a vector fixed by every full partial translation is
constant, hence \[B^{\rho_i}=\mathrm{span}\{1_i\}.\] The dual invariant
functionals are the constants in $\ell^{p'}(F_i)$, $\xi\mapsto c\sum_x\xi(x)$,
so \[B_{\rho_i}=\{\xi:\sum_x\xi(x)=0\}.\] Lemma~\ref{GWdecomp} gives the
decomposition \[\ell^p(F_i)=B^{\rho_i}\oplus B_{\rho_i}.\] The projection
onto $B^{\rho_i}$ along $B_{\rho_i}$ is
\[
p_{\rho_i}\xi=\frac1{|F_i|}\Big(\sum_y\xi(y)\Big)1_i .
\]
The matrix of $p_{\rho_i}$ is $q_i$. Since $B^\rho=\overline{\bigoplus_iB^{\rho_i}}$ and $B_\rho=\overline{\bigoplus_iB_{\rho_i}}$, we have \[p_\rho=\bigoplus_i q_i=q.\]

Proposition~\ref{uniformgap} and the hypothesis of Theorem~\ref{main}
show that every representation of $\Cu$ on an $L^p$-space has a spectral
gap. Since $\lpZ$ is uniformly convex for $1<p<\infty$,
Lemma~\ref{GWrate} applied to $\rho$ yields a single $\lambda<1$ with
\[
\|A^k-q\|_{B(\lpZ)}=\|\rho(A)^k-p_\rho\|\le\lambda^k .
\]
This is convergence in the $\sup_i$ norm. Since
\[J(T)_{(z,m),(w,n)}=T_{zw}\delta_{m1}\delta_{n1}\] and
\[Q_{(z,m),(w,n)}=q(z,w)\delta_{m1}\delta_{n1},\] we have
\[q\otimes\PN=Q,\] and therefore
\[
\lambda_{*,X}(p_X^{(*)})
=\lim_k\lambda_{*,X}(J(A^k))
=\lim_k(A^k\otimes\PN)=Q .
\]
\end{proof}

We use the notion of ghost operator from \cite[Definition 3.7]{CN}.

\begin{lem}\label{ghost}
$Q$ is a ghost operator and is non-compact.
\end{lem}

\begin{proof}
Fix $R,\varepsilon>0$. Bounded geometry gives a constant $C(R)$
bounding the number of points in every $R$-ball. Choose $B$ to be the
union of all blocks with
\[|F_i|\le (C(R)/\varepsilon)^{p/(p-1)}.\]
Only finitely many such blocks occur, since $|F_i|\to\infty$. Let $\xi$
be a unit vector supported in the $R$-ball about some $z\notin B$, and
write $\eta_i$ for its $i$-th block component. The $R$-ball meets at
most $C(R)$ blocks and every block it meets is large. For each such
block let $m_i\le C(R)$ be the number of points in the support of
$\eta_i$. Hölder's inequality gives
\[
\|q_i\eta_i\|_p^p=\frac{|\sum_y\eta_i(y)|^p}{|F_i|^{p-1}}
\le\frac{m_i^{p-1}}{|F_i|^{p-1}}\|\eta_i\|_p^p
\le\frac{\varepsilon^p}{C(R)}\|\eta_i\|_p^p .
\]
Since $\sum_i\|\eta_i\|_p^p=\|\xi\|_p^p=1$, summing over the blocks met
by the $R$-ball gives $\|Q\xi\|^p<\varepsilon^p$. For non-compactness
take unit vectors $\xi_i\in\Range(q_i\otimes\PN)$. Their supports are
pairwise disjoint, so $\|\xi_i-\xi_j\|=2^{1/p}$, while $Q\xi_i=\xi_i$.
A compact operator would send this sequence to a relatively compact
set.
\end{proof}

The following is the argument of \cite[Theorem 5.2]{CN}, with the
internal diagram chase written out in the form needed here.

For a sequence of Banach algebras $(A_i)$, Chung and Nowak write
$\prod_iA_i$ for the bounded sequences and $\bigoplus_iA_i$ for those whose
norms tend to zero \cite[Section 5]{CN}. At the level of $K_0$-groups the standard direct sum
of discrete abelian groups is understood. A zero class in
\[ \prod_iK_0(A_i)/\bigoplus_iK_0(A_i)\] therefore has a lift which is zero for
all sufficiently large $i$, and the same conclusion holds if
$\bigoplus_iK_0(A_i)$ is read in the $c_0$ sense for discrete groups. 

Let
\[
d:\Bp\longrightarrow
\frac{\prod_iB^p(F_i)}{\bigoplus_iB^p(F_i)}
\cong
\frac{\prod_i\mathcal{K}(\ell^p(F_i,\lpN))}
{\bigoplus_i\mathcal{K}(\ell^p(F_i,\lpN))}
\]
be the block-diagonal quotient map. For operators of finite propagation the blocks $F_i$ are eventually
separated by more than the propagation, so the off-diagonal terms
vanish modulo $\bigoplus_i$ and $d$ is multiplicative. Continuity
extends this to $\Bp$. Since
\[K_0(\mathcal{K}(\ell^p(F_i,\lpN)))\cong\mathbb{Z},\] it induces
\[
d_*:K_0(\Bp)\longrightarrow
\frac{\prod_i\mathbb{Z}}{\bigoplus_i\mathbb{Z}}.
\]
\begin{lem}\label{dstarlem}
For $Q=q\otimes\PN$ one has \[d_*[Q]=(1,1,1,\dots)\neq0\] in
$\prod_i\mathbb{Z}/\bigoplus_i\mathbb{Z}$. In particular
$[Q]\neq0$ in $K_0(\Bp)$.
\end{lem}

\begin{proof}
The $i$-th block of $Q$ is the rank-one projection $q_i\otimes\PN$, whose
class in \[K_0(\mathcal{K}(\ell^p(F_i,\lpN)))\cong\mathbb{Z}\] is $1$, so
\begin{equation}\label{dstar}
d_*[Q]=(1,1,1,\dots) .
\end{equation}
Infinitely many components are nonzero and the sequence is not in
$\bigoplus_i\mathbb{Z}$. The last assertion follows since $d_*$ is a
homomorphism.
\end{proof}

The following results from \cite{CN} are used in the reconstruction of
the reduced obstruction. Hyperbolicity enters through the $p$-operator
norm localization property.

\begin{cor}[{see \cite{CN}}]\label{ponl}
Hyperbolic groups have the $p$-operator norm localization property for
every $p\in[1,\infty)$.
\end{cor}

For $T\in\mathbb{C}^p[\square G]$ of propagation $S$, choose $M$ so that
\[\pi_i:G\to F_i\] is a $2S$-metric cover and distinct large blocks are
separated by more than $2S$ for $i\ge M$. Set
\[\widetilde T^{(i)}_{x,y}=T^{(i)}_{\pi_i(x),\pi_i(y)}\] when
$d(x,y)\le S$ and $0$ otherwise, and let $\varphi(T)$ be the image of
$\prod_{i\ge M}\widetilde T^{(i)}$ in
\[\prod_i\mathbb{C}^p[G]^{N_i}/\bigoplus_i\mathbb{C}^p[G]^{N_i}.\] 
This is the homomorphism $\varphi$ constructed in \cite[Section 5]{CN}.

By Corollary~\ref{ponl}, $G$ has $p$-ONL, so Lemma~\ref{phiCN} applies.

\begin{lem}[{see \cite{CN}}]\label{phiCN}
Under $p$-ONL the map $\varphi$ extends to a bounded homomorphism
\[\bar\varphi:\Bp\to\prod_iB^p(|G|)^{N_i}/\bigoplus_iB^p(|G|)^{N_i},\]
and $\bar\varphi(Q)=0$ for every ghost operator $Q$.
\end{lem}

By Lemma~\ref{ghost} and Lemma~\ref{phiCN}, 
\[\bar\varphi(Q)=0.\]
$K_0$-functoriality gives $\bar\varphi_*[Q]=0$. Choose a lift
\[(y_i)\in\prod_iK_0(B^p(|G|)^{N_i})\]
of $\bar\varphi_*[Q]$. The quotient
convention recalled above gives an index $M_r$ such that
\begin{equation}\label{phizero}
y_i=0\quad\text{for all }i\ge M_r.
\end{equation}

\begin{cor}[{see \cite{CN}}]\label{injCN}
The $\ell^p$ coarse Baum--Connes assembly map is injective for groups with
property RD in Lafforgue's class $\mathcal{C}'$.
\end{cor}

Hyperbolic groups and their subgroups lie in $\mathcal{C}'$ by \cite{MY}
and have property RD by \cite{dH}. The Banach $KK$-input is the preprint \cite{LY}.
Thus the assembly map is injective for every $N_i$.

\begin{proposition}[{see \cite{CN}}]\label{descCN}
Let $\Gamma$ be a group whose classifying space for proper actions has
finite homotopy type. For any $r>0$ there is $R>0$ such that equality in
$\lim_{s\to\infty}K_*(B^p_L(P_r(\Gamma)^{\Gamma'}))$ descends to equality in
$K_*(B^p_L(P_R(\Gamma)^{\Gamma'}))$ for every finite-index subgroup
$\Gamma'$.
\end{proposition}

The finite homotopy type hypothesis holds for hyperbolic groups by \cite[Theorem 1]{MS}, and \cite[Theorem 5.2]{CN} produces $R$ independently of the $N_i$.

\begin{proposition}[{see \cite{CN}}]\label{indCN}
For each $i$ the induction map
\[\mathrm{ind}_i:K_0(B^p_L(P_R(F_i)))\to K_0(B^p_L(P_R(G)^{N_i}))\]
is an isomorphism.
\end{proposition}

Suppose, for contradiction, that $[Q]\in\Image\mu_{\red}$, and choose
\[x\in K_0(B^p_L(P_r(\square G)))\] with $\mu_{\red}(x)=[Q]$. For fixed $R$
and $n<R$, the commutative diagram in the proof of
\cite[Theorem 5.2]{CN} has horizontal arrows the assembly maps, left
vertical arrow $\bigoplus_{i\ge n}\mathrm{ind}_i$ and right vertical
arrow $\bar\varphi_*$. Let $x_i$ be the tail component of $x$ in
$K_0(B^p_L(P_R(F_i)))$ and let $\mu_i$ denote the assembly map for
$N_i$, so that $\mathrm{ind}_i$ identifies the $F_i$-side with the
$N_i$-side. Modulo the quotient $\prod_i/\bigoplus_i$ we have
\begin{equation}\label{cndiagram}
\bar\varphi_*[Q]=[(y_i)],\qquad
y_i=\mu_i\bigl(\mathrm{ind}_i(x_i)\bigr).
\end{equation}
By \eqref{phizero} and Corollary~\ref{injCN}, $\mathrm{ind}_i(x_i)=0$
in the limit for $i\ge M_r$. Proposition~\ref{descCN} descends this to a
fixed scale $R$, independent of $i$, with $M_R\ge M_r$, and
Proposition~\ref{indCN} gives $x_i=0$ for all $i\ge M_R$.

In the quotient convention recalled above, $x_i=0$ for all $i\ge M_R$
means $x=0$ in $\lim_RK_0(B^p_L(P_R(\square G)))$. Hence
$\mu_{\red}(x)=0$, while $\mu_{\red}(x)=[Q]$ and
Lemma~\ref{dstarlem} gives $[Q]\neq0$, a contradiction. This proves
\begin{equation}\label{cn}
[Q]\neq0\quad\text{in }K_0(B^p(\square G)),\qquad
[Q]\notin\Image\mu_{\red}.
\end{equation}
\section{The maximal assembly maps}\label{assembly}

Fix $R>0$ and $*$. For $f$ in the dense subalgebra of
Definition~\ref{locmax} define
\[
(\Lambda_Lf)(t)=\lambda_{*,P_R}(f(t)).
\]
By \eqref{chain}, \[\|(\Lambda_Lf)(t)\|_{\red}\le\|f(t)\|_{\max,*}.\] Uniform
continuity is inherited from $\lambda_{*,P_R}$, and
\[\Prop(\Lambda_Lf(t))=\Prop(f(t))\to0\] because $\lambda_{*,P_R}$ is the
identity on $\mathbb{C}^p[P_RZ]$. 
Hence
\[\|\Lambda_Lf\|_{\sup,\red}\le\|f\|_{\sup,\max,*}\] and $\Lambda_L$ extends
to a continuous homomorphism
\[
\Lambda_L:C^p_{L,\max,*}(P_RZ)\longrightarrow B^p_L(P_RZ).
\]
On the dense subalgebra one has
\begin{equation}\label{eval}
e\circ\Lambda_L=\lambda_{*,P_R}\circ e_{\max},
\end{equation}
since $e_{\max}f=f(0)\in C^p_{\max,*}(P_RZ)$. Passing to $K_0$ in \eqref{eval} gives
\begin{equation}\label{evalK}
e_*\circ(\Lambda_L)_*=(\lambda_{*,P_R})_*\circ(e_{\max})_*.
\end{equation}

\begin{proposition}\label{square}
With $(\lambda_L)_*=\lim_R(\Lambda_L)_*$, the square
\[
\begin{array}{ccc}
\lim_R K_0\big(C^p_{L,\max,*}(P_RZ)\big)
 & \xrightarrow{\ \mu_{\max,*}\ } &
K_0\big(C^p_{\max,*}(Z)\big)\\[1ex]
{\scriptstyle(\lambda_L)_*}\Big\downarrow
 & & \Big\downarrow{\scriptstyle(\lambda_{*,X})_*}\\[1ex]
\lim_R K_0\big(B^p_L(P_RZ)\big)
 & \xrightarrow{\ \mu_{\red}\ } & K_0(\Bp)
\end{array}
\]
commutes, that is,
\begin{equation}\label{squareeq}
(\lambda_{*,X})_*\circ\mu_{\max,*}=\mu_{\red}\circ(\lambda_L)_* .
\end{equation}
\end{proposition}

\begin{proof}
By \cite[Section 8]{GW} and \cite[Section 2]{CN},
$\mu_{\max,*}=\lim_R(i_R^{\max})_*\circ(e_{\max})_*$ and
$\mu_{\red}=\lim_R(i_R^{\red})_*\circ e_*$. Applying \eqref{rips} on
$K$-theory, then \eqref{evalK}, gives
\[
\begin{aligned}
(\lambda_{*,X})_*\circ\mu_{\max,*}
&=\lim_R(\lambda_{*,X})_*\circ(i_R^{\max})_*\circ(e_{\max})_*\\
&=\lim_R(i_R^{\red})_*\circ(\lambda_{*,P_R})_*\circ(e_{\max})_*\\
&=\lim_R(i_R^{\red})_*\circ e_*\circ(\Lambda_L)_*\\
&=\mu_{\red}\circ(\lambda_L)_* .
\end{aligned}
\]
\end{proof}

\begin{proof}[Proof of Theorem~\ref{main}]
By Proposition~\ref{image} and functoriality of $K_0$,
\[(\lambda_{*,X})_*[p_X^{(*)}]=[Q],\] which is nonzero by \eqref{cn}.
Hence \[[p_X^{(*)}]\neq0,\] since a zero class has zero image.

Suppose $\mu_{\max,*}$ is surjective, and choose $x$ in
\[\lim_R K_0(C^p_{L,\max,*}(P_RZ))\] with
$\mu_{\max,*}(x)=[p_X^{(*)}]$. Put \[y=(\lambda_L)_*(x).\] By \eqref{squareeq},
\[
\begin{aligned}
\mu_{\red}(y)=&\mu_{\red}\big((\lambda_L)_*(x)\big)\\
=&(\lambda_{*,X})_*\big(\mu_{\max,*}(x)\big)\\
=&(\lambda_{*,X})_*[p_X^{(*)}]\\
=&[Q],
\end{aligned}
\]
contradicting \eqref{cn}, which asserts $[Q]\notin\Image\mu_{\red}$.
Thus $\mu_{\max,*}$ is not surjective.

Theorem~\ref{constone}, Corollary~\ref{kazhdan},
Proposition~\ref{image} and Proposition~\ref{square} hold for both
$*=\cLp$ and $*=\ell^p$, so the preceding argument applies to each
class and neither assembly map is surjective.
\end{proof}

\begin{rem}
For $p=2$, geometric property $(T_{L^2})$ is geometric property (T)
and Lemma~\ref{proj} uses orthogonal projections. The non-surjectivity
conclusion of \cite[Theorem 7.3]{WY12} is recovered here by a different
route, the obstruction being transported from the reduced side by
$\lambda_{*,X}$.
\end{rem}

\begin{rem}
The questions of \cite[Section 8]{GW} on the two maximal completions, on
$\mathcal{K}(L^p(\mu))$ versus $\mathcal{K}(\ell^p)$, and on the
$K$-homology identification of \cite{Yu97} remain open.
Theorem~\ref{main} concerns surjectivity of the assembly maps, and both
maximal completions give the same answer here.
\end{rem}

\end{document}